\documentclass[12 pt, a4paper]{amsart}
\usepackage{graphicx} 
\usepackage{tikz-cd,amsfonts,amsmath,amssymb,amsthm,mathrsfs,mathtools,mathptmx}
\usepackage[T1]{fontenc}
\usepackage{lmodern}
\usepackage{comment}
\usepackage{microtype}
\usepackage[margin =1 in]{geometry}
\usepackage[utf8]{inputenc}
\usepackage[dvipsnames]{xcolor}
\usepackage{hyperref}
\hypersetup{
    colorlinks=true,
    linkcolor=BrickRed,
    citecolor=Cerulean,
    urlcolor=Mahogany
}
\usepackage[
  backend=biber,
  style=alphabetic, 
  doi=true,
  url=true,
  eprint=true,
  isbn=false
]{biblatex}

\AtEveryBibitem{%
  \iffieldundef{doi}
    {}
    {\clearfield{url}%
     \clearfield{urlyear}%
     \clearfield{urlmonth}%
     \clearfield{urlday}}%
}

\AtEveryBibitem{%
  \clearfield{issn}%
  \clearfield{isbn}%
  \clearfield{language}%
}
\makeatletter
\newcommand{\sectionnotoc}[1]{%
  \begingroup
  \let\@tocwrite\@gobbletwo
  \section*{#1}%
  \endgroup
}
\makeatother
\newtheorem{Th}{Theorem}[section]

\newtheorem{Prop}[Th]{Proposition}
\newtheorem{Lem}[Th]{Lemma}
\numberwithin{equation}{section}

\newcommand{\mc}{\mathcal}
\newcommand{\mf}{\mathfrak}

\newcommand{\ol}{\overline}

\newcommand{\K}{\mathrm{K}}
\newcommand{\dlog}{\mathrm{dlog}}
\newcommand{\lilk}{\mathrm{k}}

\newcommand{\om}{\omega}
\theoremstyle{definition}
\newtheorem{Rem}[Th]{Remark}

\newcommand{\Fp}{\mathbb F_p}

\newcommand{\perf}{\mathrm{perf}}

\DeclareMathOperator{\Gal}{Gal}
\DeclareMathOperator{\Frac}{Frac}
\DeclareMathOperator{\ind}{ind}
\DeclareMathOperator{\res}{res}
\newtheorem{Cor}[Th]{Corollary}
\title[Period--Index Bounds in Higher Cohomology]
{Period--Index Bounds for Higher Cohomology Groups
over Complete Discretely Valued Fields}
\author{Sagnik Dutta}
\address{School of Mathematics, TIFR,  Mumbai-400005, India}
\email{dsagnik@math.tifr.res.in}
\begin{document}
\begin{abstract}
Let $K$ be a complete discretely valued field of mixed
characteristic $(0,p)$ whose residue field $k$ has finite
$p$-rank $n$. For odd $p$, we use Kato's filtration on Milnor K-groups to construct a
family of extensions, which we call \textit{truncated pseudo-perfect extensions}, of degree at most $p^{n-i+3}$
that split every class in $H^i(K,\mu_p^{\otimes(i-1)})$. This yields sharper period-index bounds for higher cohomology groups than previously known. Moreover, we show that the bounds that we obtain are optimal:
for every odd prime $p$, we give examples admitting a class of index exactly $p^{n-i+3}$. For $p=2$, a similar vanishing result is true under an additional assumption on the Brauer group of the residue field.
\end{abstract}
\maketitle
\tableofcontents

\section{Introduction}

The period--index problem relates the order of a Brauer class
to the degrees of its splitting fields. For a field $k$ and
a class $\alpha \in \operatorname{Br}(k)$, its period
$\operatorname{per}(\alpha)$ is its order in the Brauer group,
whereas its index $\operatorname{ind}(\alpha)$ is the degree of
the central division algebra representing $\alpha$. Equivalently,
the index is the greatest common divisor of the degrees of finite
extensions that split $\alpha$. The period divides the index, and
the two invariants have the same prime divisors. The question is
to bound the index by a power of the period uniformly over a given class of fields. For a prime $p$, the Brauer $p$-dimension $\operatorname{Br}_p\dim(k)$ is the least integer
$d \geq 0$ such that
\[
    \operatorname{ind}(\alpha)
    \mid \operatorname{per}(\alpha)^d
\]
for every $\alpha\in Br(E)[p^\infty]$, every finite extensions
$E/k$.

Similar questions arise for higher Galois cohomology, i.e., for
$\alpha \in H^i(k,\mu_p^{\otimes(i-1)})$. One defines
\[
    \operatorname{ind}(\alpha)
    =
    \gcd\bigl\{
        [E:k] :
        E/k \text{ is finite and } \alpha_E=0
    \bigr\}.
\]
Harbater, Hartmann, and Krashen introduced the splitting dimension $\operatorname{sd}_p^i(k)$, the stable splitting
dimension $\operatorname{ssd}_p^i(k)$ and the generalized stable
splitting dimension $\operatorname{gssd}_p^i(k)$ to study these
indices uniformly over finite extensions.
 The splitting dimension bounds the indices over the field $k$ itself whereas the stable splitting dimension bounds the
indices of individual classes over all the finite extensions of $k$ as well. The generalized version bounds the indices of
finite collections over all finite extension of $k$, with the index of a collection defined using common splitting fields. For the exact definitions see \cite[\S 2]{HHK23}.

Let \(K\) be a complete discretely valued field of characteristic zero with residue field $k$. For primes $\ell\neq\operatorname{char}(k)$, substantial progress
has been made on period--index bounds. Saltman proved that
the index of a Brauer class over the function field of a
$p$-adic curve divides the square of its period, provided
that the period is prime to $p$ \cite{Saltman97,Saltman98}.
Harbater--Hartmann--Krashen and Lieblich extended this theory
to function fields of curves over more general complete
discretely valued fields, obtaining bounds from corresponding
period--index information over the residue field and its
one-variable function fields \cite{HHK09,Lieblich11}.
Parimala--Suresh established uniform bounds for simultaneously
splitting finite collections of cohomology classes
\cite{PS15}. More recently, Harbater--Hartmann--Krashen
introduced stable and generalized stable splitting dimensions
and established bounds in arbitrary cohomological degree
over semiglobal fields, in terms of the corresponding
invariants of the residue field and its one-variable
function fields \cite{HHK23}.
Their work establishes bounds over
complete discretely valued fields and semiglobal fields when the
coefficient prime is different from the residue characteristic. 

The present paper concerns the case $\ell=\operatorname{char}(k)$. In this case as mentioned in \cite[Example~ 2.8]{PS14} there is no good connection between bounds of these invariants for $K$ in terms of the corresponding invariants for $k$ and the natural replacement is to consider the $p$-rank of $k$. 
Suppose that $k$ has $p$-rank $n$, i.e., $[k:k^p]=p^n$. Parimala and
Suresh established the bounds
\[
    \left\lfloor \frac{n}{2} \right\rfloor
    \leq \operatorname{Br}_p\dim(K)
    \leq 2n
    \qquad (n \geq 1),
\]
and the upper bound $1$ when $n=0$
\cite[Theorem~2.7]{PS14}; see also
\cite[Theorem~1.2]{BH}. Their work demonstrated that the
$p$-rank of the residue field provides a useful measure of the
complexity of Brauer classes over $K$.

Bhaskhar and Haase subsequently sharpened the upper bound
$\operatorname{Br}_p\dim(K) \leq n+1$ for $n \leq 3$ and the
lower bound $n \leq \operatorname{Br}_p\dim(K)$ for $n \leq 2$
\cite[Theorem~4.16]{BH}. They also constructed, for every
$n \geq 0$, examples of such fields admitting a Brauer class
of period $p$ and index $p^{n+1}$
\cite[Theorem~5.2]{BH}. These results led them to conjecture
that
\[
    n \leq \operatorname{Br}_p\dim(K) \leq n+1.
\]
Chipchakov proved the lower bound $n$ in general, in the broader
setting of Henselian discretely valued fields
\cite[Theorem~2.1]{Chi22}. 

In this setting, Srimathy introduced pseudo-perfect extensions, obtained by adjoining to \(K\) $p$-th roots of a uniformizer and of lifts of some $p$-basis of $k$. These extensions annihilate the entire group $H^i(K,\mu_p^{\otimes(i-1)})$ for every $i \geq 2$
\cite[Theorem~4.1 and Corollary~4.4]{Sri25v3} yielding
\[
    \operatorname{gssd}_p^i(K) \leq n+1
    \qquad (i \geq 2).
\]
This establishes the conjectured upper bound for the Brauer
$p$-dimension when $p$ is odd
\cite[Corollary~4.5]{Sri25v3}. The same higher-cohomology bound
holds for $p=2$ in degrees $i \geq 3$
\cite[Corollary~4.4]{Sri25v3}.

The purpose of this paper is to refine these splitting
dimensions according to the cohomological degree to get tighter bounds for higher cohomology classes (i.e. for \(i\geq 3\)) using methods analogous to \cite{Sri25v3}. 

We introduce the notion of \textit{truncated pseudo-perfect extensions} of a field $K$, denoted by $\mf{P}\mf{P}_i(K)$, which has the similar form like the pseudo-perfect extensions defined in \cite[\S 3]{Sri25v3} but carries fewer number of p-th roots of lifts of p-basis elements. More precisely, an \textit{i-truncated pseudo-perfect extension} of $K$ is of the form   
\[
K(\pi^{1/p},\ol{u_1}^{1/p},\ldots,\ol{u_i}^{1/p})
\] where $u_1,\ldots,u_i$ is a subset of a p-basis for $k$ and $\ol{u_j}$ denote a lifting of $u_j$ in $\mc{O}_K$. Therefore such an extension has degree at most $p^{i+1}$. Our main result can be stated as follows:\\
\textbf{Main Theorem:} For any odd prime $p$ and for any $L\in \mf{P}\mf{P}_{n-i+2}(K)$, the restriction map
\[
    \operatorname{Res}: H^i(K,\mu_p^{\otimes(i-1)})
    \longrightarrow
    H^i(L,\mu_p^{\otimes(i-1)})
\]
is identically zero. \par 
Thus each extension in the family splits the entire cohomology group. Applying the
result over finite extensions of $K$, whose residue fields
have the same $p$-rank as $k$, gives
\begin{equation}
    \label{eq:introduction-splitting-bound}
    \operatorname{gssd}_p^i(K)
    \leq n-i+3.
\end{equation}
Thus the number of roots required to split the class decreases
by one each time the cohomological degree increases by one.
In degree two, this recovers the bounds for Brauer groups \cite[Corollary 4.5]{Sri25v3} and in higher degrees $i\geq 3$ it sharpens the bounds on $\operatorname{gssd}_p^i(K)$ \cite[Corollary 4.4]{Sri25v3}. We note that for $i>n+2$, $H^i(K,\mu_p^{\otimes (i-1)})=0$ (see Remark \ref{rem:kato-p-dimension}). For $p=2$ and $i<n+1$, we prove the same vanishing statement under the
additional assumption $\operatorname{Br}(k')[2]=0$ for all finite extensions $k'/k$.
However, for $i=n+1,n+2$ this holds unconditionally. Hence for any prime $p$, in the \textit{top cohomology group}, i.e., $H^{n+2}(K,\mu_p^{\otimes(n+1)})$, index is at most $p$. This can be seen as a `bad characteristic' analogue of \cite[Lemma 3.4]{DRPU26} if one considers Kato's definition of $p$-dimension of a field (see Remark \ref{rem:kato-p-dimension}). 

We also give examples showing that this bound
is optimal. More precisely, for every odd prime $p$, every $n \geq 0$ and every $2 \leq i \leq n+2$, we construct a complete discretely valued
field $K$ of mixed characteristic $(0,p)$, with residue field $k$
of $p$-rank $n$ and a class
\(
    \alpha \in H^i(K,\mu_p^{\otimes(i-1)})
\)
such that
\(
    \operatorname{ind}(\alpha)=p^{n-i+3}.
\)
\par 
In \S \ref{sec:Prelims} we recall some necessary preliminaries in Milnor K-theory along with Kato's filtrations on them in the case of complete discretely valued fields. We break the proof of the main theorem into several lemmas in \S \ref{sec:Section-Main-Theorem}. In \S \ref{sec: example} we provide an example of an explicit class to show the optimality of the bounds.
\sectionnotoc{Acknowledgement}
The author would like to express sincere gratitude to Professor Srimathy Srinivasan for suggesting the problem, which is part of the author's PhD thesis, for her invaluable guidance, and for many helpful and insightful discussions throughout the course of this work.
\par\vspace{1.5\baselineskip}
\sectionnotoc{AI Disclosure}
OpenAI's ChatGPT was used solely to assist with the literature survey and to identify relevant references. No AI tools were used in the formulation of the mathematical arguments or the proofs presented in this paper. 
\par\vspace{1.5\baselineskip}
\section{Notations and Conventions}\label{sec: Notations and Conventions}
We fix the following notation that will be used throughout this paper. $K$ will denote a complete discretely valued field, equipped with a normalized valuation $\nu_K$, of characteristic $0$, $k$ is its residue field and $\operatorname{char}(k)=p>0$, $\mc{O}_K$ will denote the ring of integers and $\pi$ is a uniformizer, i.e. $\nu_K(\pi)=1$. The absolute ramification index $\nu_K(p)$ is denoted by $e_K$. For any field $M$, $\K_i(M)$ denotes the i-th Milnor K-group and $\K_i(M)/p:=\K_i(M)\otimes_\mathbb{Z} \mathbb{Z}/p\mathbb{Z}$. For an element $\alpha\in k$, we write $\widetilde \alpha$ to denote its lift in $\mc{O}_K$. For a field $F$, $\Omega^i_F$ denotes the i-th differentials over $F$. For $I=\{i_1<\cdots<i_r\}$, we write
\(
\dlog t_I =\dlog t_{i_1}\wedge\cdots\wedge \dlog t_{i_r}
\) and if $I=\varnothing$ then $\dlog t_I=1$.
\section{Main Results}\label{sec: Main results}
Before stating the main results, we note that by Remark \ref{rem:kato-p-dimension}, the groups $H^i(K,\mu_p^{\otimes (i-1)})=0$ for $i>n+2$. So in all the results below we assume that $i\leq n+2$.\par 
The following result on vanishing of the restriction map in Milnor K-groups is the main theorem of our paper. This is a refinement of \cite[Theorem 4.1]{Sri25v3}.

\begin{Th}\label{thm:Main-Theorem}
Suppose that $K$ is a complete discretely valued field of characteristic zero and $k$ is the residue field of characteristic $p>0$ and $p$-rank $n$. Assume $K$ contains a primitive p-th root of unity. Then for any extension $L/K$ with $L\in\mf{P}\mf{P}_{n-i+2}(K)$  and for any $i\geq 2$ we have the following.

\begin{enumerate}

\item[\rm (i)]
If $p$ is odd,
then the restriction map
\[
\operatorname{Res}:
\K_i(K)/p
\longrightarrow
\K_i(L)/p
\]
is identically zero.

\item[\rm (ii)]
If $p=2$, then 
the restriction map
\[
\operatorname{Res}:\K_i(K)/2\longrightarrow
\K_i(L)/2
\]
is identically zero for $i\geq n+1$. For $i<n+1$, $\operatorname{Res}$ is identically zero if $Br(k)[2]=0$.
\end{enumerate}
\end{Th}
\begin{proof}
    See \S \ref{sec:Section-Main-Theorem}.
\end{proof}
The above theorem holds if we replace $\K_i(K)/p$ with $H^i(K,\mu_p^{\otimes(i-1)})$, even without the assumption that $K$ contains primitive $p$th roots of unity. 

\begin{Th}\label{thm: bounding-invariants}
Suppose that $K$ is a complete discretely valued field of characteristic
$0$, with residue field $k$ of characteristic $p$ and p-rank \(n\). For any extension $L$ with $L\in \mf{P}\mf{P}_{n-i+2}(K)$, we have the following.
\begin{enumerate}

\item[\rm (i)]
Let $p$ be an odd prime. Then the restriction map
\[
\operatorname{Res}:
H^i\bigl(K,\mu_p^{\otimes(i-1)}\bigr)
\longrightarrow
H^i\bigl(L,\mu_p^{\otimes(i-1)}\bigr)
\]
is identically zero.

\item[\rm (ii)]
Suppose $p=2$.
Then the restriction map
\[
\operatorname{Res}:
H^i(K,\mathbb{Z}/2)
\longrightarrow
H^i(L,\mathbb{Z}/2)
\]
is identically zero for $i\geq n+1$.
For $i<n+1$, $\operatorname{Res}$ is identically zero if $Br(k)[2]=0$.
\end{enumerate}
\end{Th}
\begin{proof}
    By Remark \ref{thm: p-th-roots-in-K}, we may identify $H^i(K,\mu_p^{\otimes (i-1)})\simeq H^i(K,\mu_p^{\otimes i}) \simeq\K_i(K)/p$. Then the result follows from Theorem \ref{thm:Main-Theorem} and functoriality of the isomorphism in Theorem \ref{thm: Bloch-Kato}.
\end{proof}
As a corollary we get the following upper bounds on the higher cohomological invariants. \par 

Since the map in Theorem \ref{thm:Main-Theorem} is identically zero, any finite collection of cohomology classes also split under the restriction maps. Thus we obtain the same bounds for generalized stable splitting dimensions. 
\begin{Cor}\label{thm: better-stable-splitting-bounds}
Suppose that $K$ is a complete discretely valued field of characteristic
$0$, with residue field $k$ of characteristic $p>0$ and $p$-rank $n$. For $i\geq 2$, we have the following. 

\begin{enumerate}
\item[\rm (i)]
For any odd prime $p$,
\begin{equation}
 \operatorname{gssd}_p^i(K)\leq n-i+3,
 \label{eq:gssd-for-p-odd}
\end{equation}
\item[\rm (ii)]
Let $p=2$. Then for $i\geq n+1$, \eqref{eq:gssd-for-p-odd} holds unconditionally and for $i< n+1$, \eqref{eq:gssd-for-p-odd} holds if $Br(k')[2]=0$ for all finite extensions $k'/k$. \par
This is sharper than previously known bounds \cite[Corollary 4.4]{Sri25v3}. 
\end{enumerate}
\end{Cor} 
We also show that the bounds obtained above cannot be sharpened further in general. 
\begin{Th}\label{thm:optimal-bounds}
    For any odd prime $p$, the bounds obtained in Corollary \ref{thm: better-stable-splitting-bounds} are optimal. More precisely for every odd prime $p$, there exists a mixed characteristic complete discretely valued field $K$ with residue field $k$ of $p$-rank $n$ and a class $\alpha\in H^i(K,\mu_p^{\otimes(i-1)})$ such that $\operatorname{ind}(\alpha)=p^{n-i+3}$. 
\end{Th} 
\begin{proof}
    See Theorem \ref{thm:example}.
\end{proof}
\section{Preliminaries} \label{sec:Prelims}
\subsection{The de Rham--Witt Complex and Cohomology in Positive Characteristic}

Let $X$ be a scheme, smooth of characteristic $p>0$. Suppose
\[
N=p^s m,
\qquad
p\nmid m, s\geq 0.
\] 
In the derived category of abelian sheaves on $X_{\mathrm{\acute{e}t}}$, for $r\geq 0$, define
\[
(\mathbb{Z}/N)(r)
:=
(\mathbb{Z}/m)(r)
\oplus
W_s\Omega^r_{\log,X}[-r],
\]
where $W_s\Omega^r_{\log,X}$ denotes the logarithmic part of the
de Rham--Witt complex on $X_{\mathrm{\acute{e}t}}$.

Let $K$ be a field of characteristic $p>0$ and let $N\neq 0$. Following Kato
\cite{KAT89}, define
\[
H_N^q(K)
:=
H^q\Bigl(
(\operatorname{Spec}K)_{\mathrm{\acute{e}t}},
(\mathbb{Z}/N)(q-1)
\Bigr).
\]
Set
\[
H^q(K)
:=
\varinjlim_N H_N^q(K).
\]

In degree $q=2$, one has
\[
H_p^2(K)
\simeq
\operatorname{Br}(K)[p],\qquad
H^2(K)
\simeq
\operatorname{Br}(K).
\]
\subsection{Milnor $K$-Theory}

In this section, $K$ denotes an arbitrary field.

The Milnor $K$-groups of $K$ are defined as follows. Set
\[
\K_0(K):=\mathbb{Z},
\]
and, for $n>0$, define
\[
\K_n(K)
:=
\frac{(K^\times)^{\otimes n}}
{\left\langle
a_1\otimes\cdots\otimes a_n:
a_i+a_j=1 \text{ for some } i\neq j
\right\rangle}.
\]
The image of
$x_1\otimes\cdots\otimes x_n$
in $\K_n(K)$ is denoted by
$\{x_1,\ldots,x_n\}$
and is called a \emph{symbol}.\par

For a discretely valued field $K$ with residue field $k$ there are homomorphisms
\[
\partial: \K_i(K)\to \K_{i-1}(k),
\]known as the tame symbol and the specialization map 
\[
s_\pi: \K_i(K)\to \K_i(k),
\]with respect to a chosen uniformizer $\pi$. (See \cite[Proposition 7.1.4]{CSAGC}) \par 

If $L/K$ is a finite extension then there is a norm homomorphism \[N_{L/K}:\K_i(L)\to \K_i(K)\] satisfying the following properties \cite[Chapter 1, \S 5]{Bass-Tate} \cite[Chapter IX, \S 3]{FB02} \cite[\S 1.7]{Kato80II}: \par 

1. Linearity: $N_{L/K}:\K_*(L)\to \K_*(K)$ is a homomorphism of left $\K_*(K)$-modules. \par 
2. Transitivity: If $M$ is an intermediate extension then $N_{L/K}=N_{M/K}N_{L/M}$. \par 
3. Projection formula: Given $\alpha\in \K_i(L)$ and $\beta\in \K_j(K)$, one has 

\[
N_{L/K}\{\alpha,\beta_L\}=\{N_{L/K}(\alpha),\beta\}
\] . \par 

The connection between Milnor $K$-theory and Galois cohomology is given
by the norm residue isomorphism theorem.

\begin{Th}[\cite{V03}, \cite{V11}]\label{thm: Bloch-Kato}
\label{thm:norm-residue-isomorphism}
Let $F$ be a field and let $\ell$ be a prime invertible in $F$. Then, for
every $n\geq 0$, the Galois symbol
\[
\K_n(F)/\ell
\longrightarrow
H^n\bigl(F,\mu_\ell^{\otimes n}\bigr)
\]
given by
\[
\{a_1,\ldots,a_n\}
\longmapsto
(a_1)\cup\cdots\cup(a_n)
\]
is an isomorphism.
\end{Th}
For the rest of this section $F$ will denote a field of characteristic $p>0$.\par
\subsection{Differential Forms over $F$}\label{sec:Diff-forms}
If $\{v_1,\ldots,v_n\}$ is a p-basis for $F$, 
then 
\(\{\theta_\sigma:\sigma\in\Sigma_i\}\)
forms an $F$-basis of $\Omega_F^i$, 
where 
\[
\theta_\sigma
:=
\frac{dv_{\sigma_1}}{v_{\sigma_1}}
\wedge
\frac{dv_{\sigma_2}}{v_{\sigma_2}}
\wedge\cdots\wedge
\frac{dv_{\sigma_i}}{v_{\sigma_i}}.
\] and
\[
\Sigma_i :=
\left\{
\sigma=(\sigma_1,\ldots,\sigma_i):
1\leq \sigma_1<\sigma_2<\cdots<\sigma_i\leq n
\right\}.
\] \par 
We equip $\Sigma_i$ with the lexicographic ordering. For
\(
\delta=(\delta_1,\ldots,\delta_i)\in\Sigma_i,
\)
define
\[
\Omega^i_{<\delta,F}
:=
\operatorname{Span}_F
\{\theta_\sigma:\sigma<\delta\}.
\]
\subsection{Cartier Operator and Kato's Lemma}\label{sec:cartier-operator}

Consider the de Rham complex of differential forms over $F$:
\[
\cdots
\xrightarrow{\,d\,}
\Omega_F^i
\xrightarrow{\,d\,}
\Omega_F^{i+1}
\xrightarrow{\,d\,}
\cdots .
\]
For each $i\geq 0$, set
\[
Z_F^i
:=
\ker\bigl(d:\Omega_F^i\to\Omega_F^{i+1}\bigr),\qquad
B_F^i
:=
\operatorname{Im}\bigl(d:\Omega_F^{i-1}\to\Omega_F^i\bigr),
\]
the spaces of closed and exact $i$-forms, respectively. The cohomology of
the de Rham complex is described by the Cartier operator.

\begin{Th}[\cite{JLCT1}, Theorem 1.3.1]
For every $i\geq 0$, there exists a unique isomorphism, called the inverse Cartier operator,  
\[
\gamma_i:
\Omega_F^i
\xrightarrow{\ \sim\ }
Z_F^i/B_F^i
\]
such that
\[
x\frac{dy_1}{y_1}
\wedge\cdots\wedge
\frac{dy_i}{y_i}
\longmapsto
x^p
\frac{dy_1}{y_1}
\wedge\cdots\wedge
\frac{dy_i}{y_i}
\pmod{B_F^i}.
\]
\end{Th}

Define
\(
\wp_i
:=
\gamma_i-\operatorname{Id}:
\Omega_F^i
\longrightarrow
\Omega_F^i/B_F^i.
\)
For $i=0$, this is the Artin--Schreier homomorphism
\[
\wp_0:F\longrightarrow F,
\qquad
x\longmapsto x^p-x.
\]
We denote its kernel by
\(
\nu_i(F):=\ker(\wp_i).
\)
\begin{Prop}[{\cite[Proposition 9.2.5, Theorem 9.3.3, Corollary 9.4.4]{CSAGC}}]\label{thm: Cokernel-of-cartier-op}
For every integer $i\geq 0$, there are natural isomorphisms
\[
\nu_i(F)\simeq \Omega^i_{\log,F}, \qquad
H^{i+1}_p(F)
\simeq
\operatorname{Coker}(\wp_i)
=
\frac{\Omega^i_F}
{\wp_i(\Omega^i_F)+B^i_F}.
\]

In particular, for $i=1$, there is an isomorphism
\[
\frac{\Omega^1_F}
{\wp_1(\Omega^1_F)+B^1_F}
\xrightarrow{\ \sim\ }
\operatorname{Br}(F)[p]
\]
given by
\(
\overline{a\,\dlog b}
\longmapsto [a,b),
\)
where
\[
[a,b)
=
\left\langle
x,y
\;\middle|\;
x^p-x=a,\;
y^p=b,\;
xy=y(x+1)
\right\rangle.
\]
\end{Prop}
Let $E/F$ be a purely inseparable extension. Define
\[
\Omega^i(E/F):=\ker\bigl(\Omega_F^i\longrightarrow\Omega_E^i
\bigr),\qquad
\nu_i(E/F)
:=
\Omega^i(E/F)\cap\nu_i(F).
\]

The following lemma of Kato is useful for computing $\nu_i(E/F)$.
Milnor $K$-theory modulo $p$ is related to logarithmic differential forms
by the Bloch--Gabber--Kato theorem.

\begin{Th}[\cite{BK86}]\label{thm:B-G-K-theorem}
Let $\Omega^i_{log,F}$ denote the subgroup of $\Omega^i_F$ generated additively by the symbols $dx_1/x_1\wedge \cdots \wedge dx_i/x_i$ for $x_i\in F^\times$. Then, for every $i\geq 0$, there is an isomorphism
\[
\dlog:
\K_i(F)/p
\xrightarrow{\ \sim\ }
\Omega^i_{\log,F}
\]
given by
\[
\{a_1,a_2,\ldots,a_i\}
\longmapsto
\frac{da_1}{a_1}
\wedge
\frac{da_2}{a_2}
\wedge\cdots\wedge
\frac{da_i}{a_i}.
\]
\end{Th}
\subsection{Kato's Filtration}\label{sec:kato-filtration}
In this section we give a brief introduction to Kato's filtration on Milnor K-groups. For each $m>0$ let $\operatorname V^m(\K_i(K))$ denote the subgroup of $\K_i(K)$ generated by symbols of the form $\{u,x_1,\ldots,x_{i-1}\}$ where $u\in U^m_K=1+(\pi^m)\mc{O}_K$. Set $\operatorname V^0(\K_i(K)):=\K_i(K)$. This gives a decreasing filtration on $\K_i(K)$. Define $\operatorname V^m(\K_i(K)/p)$ to be the image of $\operatorname V^m(\K_i(K))$ inside $\K_i(K)/p$.  
For a finite extension of complete discretely valued fields $L/K$ the norm maps preserve the filtrations in the following sense. \par
\begin{Lem}[\cite{MM11}, Theorem 1.1]\label{thm: Norm-preservation}
Let $L/K$ be a finite extension of complete discretely valued fields, and let $e=e(L/K)$ denote its ramification index. Then, for every $m\geq 0$,
\[
N_{L/K}\Bigl(
\operatorname V^{em}\bigl(\K_i(L)\bigr)
\Bigr)
\subseteq
\operatorname V^m\bigl(\K_i(K)\bigr).
\]
\end{Lem}
\begin{Lem}
If $K$ contains a primitive $p$-th root of unity, say $\zeta_p$, then $\nu_K(\zeta_p-1)=e_K/(p-1)$. In particular, $pe_K/(p-1)\in\mathbb{Z}$. 
\end{Lem} 
\begin{proof}
     \cite[Proposition 4.1.2]{JLCT1}.
\end{proof}
The following isomorphisms, due to Kato (\cite{Kat79},\cite{KAT89},\cite{JLCT1}), will play a major role in this paper. \par
\begin{Th}\label{thm:Kato-isomorphism}
Suppose $K$ contains a primitive $p$-th root of unity, $\zeta_p$. 
Fix a uniformizer $\pi$. Set
\[
\operatorname{gr}^m(\K_i(K)/p)
:=
\operatorname V^m(\K_i(K)/p)/\operatorname V^{m+1}(\K_i(K)/p)
\]
for $m\geq 0$. Then we have the following isomorphisms.

\begin{enumerate}

\item[\rm (i)] For $m=0$
\begin{equation}\label{eq:kato-gr0}
\operatorname{gr}^0(\K_i(K)/p)
\xrightarrow{\ \sim\ }
\K_{i-1}(k)/p \oplus \K_i(k)/p
\xrightarrow{\ \sim\ }
\Omega^{i-1}_{\log,k}\oplus\Omega^i_{\log,k}.
\end{equation}
The first isomorphism is given by $(\partial,s_\pi)$ and is followed by
the isomorphism of Theorem \ref{thm:B-G-K-theorem}.

\item[\rm (ii)]
For $1\leq m<e_Kp/(p-1)$ and $p\nmid m$,
\begin{equation}\label{eq:kato-prime-to-p}
\begin{aligned}
\Omega^{i-1}_k
&\xrightarrow{\ \sim\ }
\operatorname{gr}^m(\K_i(K)/p),
\\[4pt]
\ol{x}\frac{d\ol{y_1}}{\ol{y_1}}
\wedge\cdots\wedge
\frac{d\ol{y_{i-1}}}{\ol{y_{i-1}}}
&\longmapsto
\{1+\pi^m x,y_1,\ldots,y_{i-1}\}
\pmod{\operatorname V^{m+1}(\K_i(K)/p)}.
\end{aligned}
\end{equation}

\item[\rm (iii)]
For $1\leq m<e_Kp/(p-1)$ and $p\mid m$,
\begin{equation}\label{eq:kato-divisible-by-p}
\begin{aligned}
\Omega^{i-1}_k/Z^{i-1}_k
\oplus
\Omega^{i-2}_k/Z^{i-2}_k
&\xrightarrow{\ \sim\ }
\operatorname{gr}^m(\K_i(K)/p),
\\[6pt]
\left(
\ol{x}\frac{d\ol{y_1}}{\ol{y_1}}
\wedge\cdots\wedge
\frac{d\ol{y_{i-1}}}{\ol{y_{i-1}}},
\,0
\right)
&\longmapsto
\{1+\pi^m x,y_1,\ldots,y_{i-1}\}
\pmod{\operatorname V^{m+1}(\K_i(K)/p)},
\\[6pt]
\left(
0,\,
\ol{x}\frac{d\ol{y_1}}{\ol{y_1}}
\wedge\cdots\wedge
\frac{d\ol{y_{i-2}}}{\ol{y_{i-2}}}
\right)
&\longmapsto
\{1+\pi^m x,y_1,\ldots,y_{i-2},\pi\}
\pmod{\operatorname V^{m+1}(\K_i(K)/p)}.
\end{aligned}
\end{equation}

\item[\rm (iv)]
For $m=e_Kp/(p-1)$, if we identify
\[
H^{r+1}_p(k)
\simeq
\operatorname{Coker}
\left(
\wp_r:\Omega^r_k\longrightarrow\Omega^r_k/B^r_k
\right)
\]
then
\begin{equation}\label{eq:kato-top-graded-piece}
\begin{aligned}
H^i_p(k)\oplus H^{i-1}_p(k)
&\xrightarrow{\ \sim\ }
\operatorname{gr}^m(\K_i(K)/p),
\\[6pt]
\left(
\ol{x}\frac{d\ol{y_1}}{\ol{y_1}}
\wedge\cdots\wedge
\frac{d\ol{y_{i-1}}}{\ol{y_{i-1}}},
\,0
\right)
&\longmapsto
\{1+(\zeta_p-1)^px,
y_1,\ldots,y_{i-1}\},
\\[6pt]
\left(
0,\,
\ol{x}\frac{d\ol{y_1}}{\ol{y_1}}
\wedge\cdots\wedge
\frac{d\ol{y_{i-2}}}{\ol{y_{i-2}}}
\right)
&\longmapsto
\{1+(\zeta_p-1)^px,
y_1,\ldots,y_{i-2},\pi\}.
\end{aligned}
\end{equation}
\item[\rm (v)]
For $m>e_Kp/(p-1)$, we have
\begin{equation}\label{eq:higher-filtration}
\operatorname V^m(\K_i(K)/p)=0.
\end{equation}
\end{enumerate}
\end{Th}
\begin{Rem}\label{rem:kato-p-dimension}
    If the $p$-rank of $k$ is $n$ then the cohomology groups $H^i(K,\mu_p^{\otimes(i-1)})$ vanish for $i>n+2$. It follows from the notion of the \textit{p-dimension of a field} introduced by Kato \cite[Section 0]{KatoGaloisCohomology1982}. It is a generalization of the usual  cohomological p-dimension. It is defined as follows. For a field $F$, if $\operatorname{char}(F)\neq p$, then $\dim_p(F):=\operatorname{cd}_p(F)$, where $\operatorname{cd}_p(F)$ denotes the $p$-th cohomological dimension. Otherwise if $[F:F^p]=p^n$ 
    \[
        \dim_p(F):=\begin{cases}
        n & \text{ if }H^{n+1}_p(F')=0 \text{ for all } F'/F \text{ finite} \\
         n+1 & \text{else}. 
        \end{cases}
    \] 
For a complete discretely valued field \(K\) with residue field $k$,  
\[
    \operatorname{dim}_p(K)=\operatorname{dim}_p(k)+1
\] (see \cite{KatoGaloisCohomology1982}). So the right side is bounded above by $p$-rank$(k)+2$. Therefore, we only need to consider the groups  $H^i(K,\mu_p^{\otimes (i-1)})$ where $2\leq i \leq n+2$. 
\end{Rem}

\begin{Rem}\label{thm: p-th-roots-in-K}
While computing these invariants, one may always assume that the field
$K$ contains all $p$-th roots of unity. Let $L\in\mf{P}\mf{P}_{n-i+2}(K)$ and consider the following commutative diagram
\[
\begin{tikzcd}
    H^i\bigl(K,\mu_p^{\otimes(i-1)}\bigr) \arrow[r] \arrow[d]& H^i\bigl(K(\zeta_p),\mu_p^{\otimes(i-1)}\bigr)\arrow[d] \\
    H^i\bigl(L,\mu_p^{\otimes(i-1)}\bigr) \arrow[r] & H^i\bigl(L(\zeta_p),\mu_p^{\otimes(i-1)}\bigr) .
\end{tikzcd}
\]
As $[K(\zeta_p):K]$ is prime to $p$ and $[L:K]$ is $p$-power extension, $K(\zeta_p)$ and $L$ are linearly disjoint over $K$. So,
\[
L(\zeta_p)=L\otimes_K K(\zeta_p).
\]
It suffices to show that right vertical map is identically zero. Indeed, then the composition 
\[
    H^i\bigl(K,\mu_p^{\otimes(i-1)}\bigr)\to H^i\bigl(L,\mu_p^{\otimes(i-1)}\bigr)\to H^i\bigl(L(\zeta_p),\mu_p^{\otimes(i-1)}\bigr)
\] is identically zero. But $[L(\zeta_p):L]$ is prime to $p$, so the second arrow is injective from the restriction corestriction formula. Therefore, the left vertical arrow is identically zero. \par 
The advantage of passing to $K(\zeta_p)$ is that $\mu_p$ becomes a
trivial Galois module via $1\mapsto \zeta_p$. Consequently, there is an identification
\[
H^i\bigl(K(\zeta_p),\mu_p^{\otimes(i-1)}\bigr)
\simeq
H^i\bigl(K(\zeta_p),\mu_p^{\otimes i}\bigr).
\]
By Theorem \ref{thm: Bloch-Kato}, the latter group is isomorphic to
\(
\K_i\bigl(K(\zeta_p)\bigr)/p.
\)
Thus, after adjoining the $p$-th roots of unity, one may use tools from Milnor
$K$-theory to study these invariants.
\end{Rem}
\section{Proof of Theorem \ref{thm:Main-Theorem}}\label{sec:Section-Main-Theorem}
The isomorphisms \eqref{eq:kato-prime-to-p},\eqref{eq:kato-divisible-by-p} and \eqref{eq:kato-top-graded-piece} tell us that the elements that are already in $\operatorname V^1(\K_i(K)/p)$ (or more generally in deeper filtration subgroups) are easier to handle. 
\begin{Lem}\label{lem:V1-piece}
Suppose that $\alpha\in \operatorname V^1(\K_i(K)/p).$
Then, under the restriction map
\[
\operatorname{Res}:
\K_i(K)/p
\longrightarrow
\K_i\Bigl(K\bigl(\pi^{1/p},u_1^{1/p},
\ldots,
u_{n-i+2}^{1/p}\bigr)\Bigr)/p,
\]
the image of $\alpha$ vanishes; that is,
$\operatorname{Res}(\alpha)=0.$
\end{Lem}

\begin{proof}
Set 
\(
    L=K(\pi^{1/p},u_1^{1/p},u_2^{1/p},\ldots,u_{n-i+2}^{1/p}).
\) From \eqref{eq:kato-prime-to-p}, \eqref{eq:kato-divisible-by-p} and
\eqref{eq:kato-top-graded-piece}, every element of
$\operatorname V^1(\K_i(K)/p)$ can be expressed as a sum of symbols of the following
three types:

\begin{enumerate}
\item[\rm (i)]
\[
\{y_1,\ldots,y_{i-1},\pi\},
\qquad
y_j\in\mc{O}_K^\times.
\]

\item[\rm (ii)]
\[
\{1+\pi^m x,
u_{\sigma_1},\ldots,u_{\sigma_{i-1}}\},
\]
where
$
0<m<\frac{pe_K}{p-1}, x\in\mc{O}_K^\times$
and
$(\sigma_1,\ldots,\sigma_{i-1})\in\Sigma_{i-1}.$
\item[\rm (iii)]
\[
\{1+(\zeta_p-1)^p x,
u_{\sigma_1},\ldots,u_{\sigma_{i-1}}\},
\]
for some $x\in\mc{O}_K^\times$ and
$(\sigma_1,\ldots,\sigma_{i-1})\in\Sigma_{i-1}.$
\end{enumerate}

Clearly, every symbol of type {\rm (i)} vanishes after restriction to $L$
since $\pi$ becomes a $p$-th power in this extension.

For symbols of types {\rm (ii)} and {\rm (iii)}, note that for every
$\sigma\in\Sigma_{i-1}$ we have
\[
\{1,2,\ldots,n-i+2\}
\cap
\{\sigma_1,\ldots,\sigma_{i-1}\}
\neq\emptyset.
\]
Hence at least one of the entries
$u_{\sigma_1},\ldots,u_{\sigma_{i-1}}$
becomes a $p$-th power over $L$.
Therefore every symbol of types {\rm (ii)} and {\rm (iii)} also vanishes
after restriction to $L$. Consequently,
$\operatorname{Res}(\alpha)=0.$
\end{proof}

Since $\pi$ becomes a $p$-th power after restriction to $L\in \mf{P}\mf{P}_{n-i+2}(K)$, using multilinearity of K-groups any symbol from $\K_i(K)/p$ can be written with entries coming from $\mc{O}_K^\times$. So for any symbol $\alpha\in \K_i(K)/p$, we have $\partial(\alpha)=0$, where $\partial$ is the tame symbol.\par 
From Kato's isomorphism \eqref{eq:kato-gr0} we get the image of  $\alpha\in \operatorname{gr}^0(\K_i(K)/p)$ is trivial for $i=n+1,n+2$. Hence $\alpha\in \operatorname{V^1}(\K_i(K)/p)$ and using Lemma \ref{lem:V1-piece} we have $\operatorname{Res}(\alpha)=0$.  \par 
From now on we assume $i<n+1$.
We first establish several lemmas needed to prove Theorem \ref{thm:Main-Theorem}. \par 
\begin{Lem}\label{thm:sum-of-pth-powers}
Let
\(
\{a_1,\ldots,a_i\}\in \K_i(K)/p
\) such that
\[
a_1=\sum_j b_j^p\in \mc{O}_K^\times
\]
for some $b_j\in\mc{O}_K$. Then
\[
\{a_1,a_2,\ldots,a_i\}
\in
\operatorname V^{e_K}\bigl(\K_i(K)/p\bigr).
\]
\end{Lem}

\begin{proof}
Follows directly from \cite[Lemma~6.6]{Sri25v3}.
\end{proof}
\begin{Lem}[\cite{Kat79}, Lemma 2]\label{thm: Kato-filtration-lemma}
For $i,j\geq 1$, let $\operatorname V^{i,j}(\K_2(K)/p)$ denote the subgroup of $\K_2(K)/p$ generated by symbols of the form $\{u,v\}$ where $u\in U^i_K$ and $v\in U^j_K$. Then 
\[
\operatorname V^{i,j}(\K_2(K)/p)\subset \operatorname V^{i+j}(\K_2(K)/p).
\] Moreover, if $u=1+x$ and $v=1+y$ for $x\in\mf{m}_K^i$ and $y\in \mf{m}_K^j$, respectively, then 

\[
\{1+x,\,1+y\}
\equiv
\{1+xy,\,-x^{-1}\}
\pmod{\operatorname V^{\,i+j+1}(\K_2(K))}.
\]
\end{Lem}
For $r \ge 2$, we similarly write $V^{i,j}(\K_r(K)/p)$ for the subgroup
of $\K_r(K)/p$ generated by symbols of the form $\{u,v,x_3,\ldots,x_r\}$ with
$u \in U_K^i$, $v \in U_K^j$, and $x_3,\ldots,x_r \in K^\times$.
\par 

The following lemma was proved in \cite[Theorem~5.7]{MARCOSOBEICH18} for $p=2$. The proof for an arbitrary prime is similar. For the sake of completeness we include  the proof below. 
\begin{Lem}[\cite{MARCOSOBEICH18}, Theorem 5.7]\label{thm: kernel-of-modular-extensions}Suppose $F=F^{p-1}$. Then for $F'=F(u_1^{1/p},u_2^{1/p},\ldots,u_r^{1/p})$, $1\leq r\leq n$ 
\[
\nu_i(F'/F)= \langle \frac{dx}{x}\wedge \nu_{i-1}(F): x\in F^p(u_1,u_2,\ldots,u_r)^\times \rangle. 
\]
\end{Lem}
\begin{proof} Clearly the right hand side is contained in the left hand side. We use the same notations as in Section \ref{sec:Diff-forms}. We use induction on the indexing set $\Sigma_i$ which is equipped with lexicographic ordering. The least possible index is $\delta_{min}=(1,2,\ldots,i)$.  Let $\om\in \nu_i(F'/F)$. By \cite[Theorem 4.1]{MARCOSOBEICH18}, $\omega\in \sum_{j=1}^r (du_j\wedge \Omega^{i-1}(F))\cap \nu_i(F)$. Suppose that $\om=\sum_{\sigma\in \Sigma_i} x_\sigma\theta_\sigma$ with $\delta$ being the largest index such that $x_\delta\neq 0$. If $\delta=\delta_{min}$ then 
\[
\omega=x_{\delta_{min}}\theta_{\delta_{min}}
\] as $\Omega^i_{<\delta_{min}}=0$. Since 
\[
\wp(\om)=(x_{\delta_{min}}^p-x_{\delta_{min}})\theta_{\delta_{\min}}.
\] Using \cite[Lemma 2]{KatoGaloisCohomology1982} we find $b_j\in F^p(u_t: t\leq j)$ such that 
\[
\om=\frac{db_1}{b_1}\wedge \frac{db_2}{b_2}\wedge \cdots \wedge \frac{db_i}{b_i}. 
\] Here clearly $\om\in \langle \dlog x\wedge \nu_{i-1}(F): x\in F^p(u_1,u_2,\ldots,u_r)^\times\rangle$. This proves the base case of the induction.\par  For the inductive step, assume $\om\in \nu_i(F'/F)=(\sum_{j=1}^rdu_j\wedge \Omega^{i-1}_F)\cap \nu_i(F)$. 
Then 
\[
\om=x_\delta\theta_\delta + \om_{<\delta}
\] where $\om_{<\delta}\in \Omega^i_{<\delta,F}$. If $\delta=(\delta_1,\ldots,\delta_i)$, then observe that $\delta_1\leq r$. This is because the indices are in increasing order and each basis term consists of at least one of $du_1,\ldots,du_r$. If $\wp$ denotes the map $\gamma-Id: \Omega^i_F\to \Omega^i_F/B^i_F$   
then 
\[
\wp(\om)= (x_\delta^p-x_\delta)\theta_\delta+\wp(\om_{<\delta}).
\] Since $\om\in \nu_i(F)$ we have $\wp(\om)\in B^i_F$ (\cite{CSAGC}, Corollary 9.4.4) and hence we get 
\[
(x_\delta^p-x_\delta)\theta_\delta\in B^i_F+\Omega^i_{<\delta,F}.
\] By Lemma \cite[Lemma 2]{KatoGaloisCohomology1982}
there exists $a_j\in F^p(u_t: t\leq \delta_j)$ for $1\leq j\leq i$ such that 
\[
x_\delta\theta_\delta= \frac{da_1}{a_1}\wedge \frac{da_2}{a_2}\wedge \cdots \wedge \frac{da_i}{a_i}+v_{<\delta}
\] where $v_{<\delta}\in \Omega^i_{<\delta,F}$. Now since $\delta_1\leq r$ we must have $a_1\in F^p(u_1,..,u_r)^\times$. Let us denote 
\[
   \psi=\frac{da_1}{a_1}\wedge \frac{da_2}{a_2}\wedge \cdots \wedge \frac{da_i}{a_i}
\]
then clearly $\psi\in \langle \frac{dx}{x}\wedge \chi: x\in F^p(u_1,u_2,\ldots,u_r)^\times, \chi\in \nu_{i-1}(F) \rangle$. So we get that 
\[
\om-\psi=v_{<\delta}+\om_{<\delta}.
\] Thus $\om-\psi$ has its largest index strictly smaller than $\delta$. So we invoke the induction on the largest index that appears with non-zero coefficient in the expansion of $\om-\psi$ by $\theta_\sigma$ for $\sigma\in \Sigma_i$, to conclude that $\om-\psi\in \langle \frac{dx}{x}\wedge \chi: x\in F^p(u_1,u_2,\ldots,u_r)^\times, \chi\in \nu_{i-1}(F) \rangle$. Therefore $\om\in \langle \frac{dx}{x}\wedge \chi: x\in F^p(u_1,u_2,\ldots,u_r)^\times, \chi\in \nu_{i-1}(F) \rangle$.
\end{proof}
\begin{Lem}\label{thm: main-lemma} Suppose $F=F^{p-1}$. For an extension $E/F$ we write $\lilk_i(E/F)$ for the kernel of the restriction map $\K_i(F)/p \to \K_i(E)/p$. Then for $F'=F(u_1^{1/p},u_2^{1/p},\ldots,u_r^{1/p})$
\[
\lilk_i(F'/F)=\langle \{x\}\cdot \alpha: x\in F^p(u_1,u_2,\ldots,u_r)^\times,\alpha\in \K_{i-1}(F)/p\rangle.
\]
\end{Lem}
\begin{proof}
    This follows directly from  Lemma \ref{thm: kernel-of-modular-extensions}, Theorem \ref{thm:B-G-K-theorem} and its functoriality. 
\end{proof}
\par 

\begin{proof}(Theorem \ref{thm:Main-Theorem})
Let
\(
\alpha=\{x_1,x_2,\ldots,x_i\}\in \K_i(K)/p.
\)
with $x_j\in\mc{O}_K^\times$ for $j=1,\ldots,i$.

Under the specialization map with respect to the
uniformizer $\pi$, we obtain
\[
s_\pi(\alpha)
=
\{\ol{x_1},\ol{x_2},\ldots,\ol{x_i}\}
\in \K_i(k)/p.
\]
Via Theorem \ref{thm:B-G-K-theorem}, this corresponds to
\[
\frac{d\ol{x_1}}{\ol{x_1}}
\wedge
\frac{d\ol{x_2}}{\ol{x_2}}
\wedge\cdots\wedge
\frac{d\ol{x_i}}{\ol{x_i}}
\in \Omega^i_{\log,k},
\]
which vanishes over
\[
k'=k\bigl(
\ol{u_1}^{1/p},
\ol{u_2}^{1/p},
\ldots,
\ol{u_{n-i+2}}^{1/p}
\bigr).
\]

We now consider the following two cases.

\medskip

\noindent\textbf{Case 1: $p$ is an odd prime.}

In this case, it need not be true that
$k=k^{p-1}$. We therefore pass to $k^\dagger$,
the fixed field of a pro-$p$ Sylow subgroup
\[
P\subset \operatorname{Gal}(k^s/k).
\]
Note that $k^\dagger$ has no nontrivial finite
extension of degree prime to $p$, and hence
\[
k^\dagger=(k^\dagger)^{p-1}.
\]

Using the identification of
Theorem \ref{thm:B-G-K-theorem}, we obtain
\[
s_\pi(\alpha)_{k^\dagger}
\in
\nu_i\Bigl(
k^\dagger(
\ol{u_1}^{1/p},
\ol{u_2}^{1/p},
\ldots,
\ol{u_{n-i+2}}^{1/p}
)/k^\dagger
\Bigr).
\]
Here we use the fact that
\[
\ol{u_1},\ol{u_2},\ldots,\ol{u_{n-i+2}}
\]
remain part of a $p$-basis after passing to
$k^\dagger$.

By Lemma \ref{thm: kernel-of-modular-extensions},
we may write
\[
s_\pi(\alpha)_{k^\dagger}
=
\sum_t
\{c_t,y_{t_1},\ldots,y_{t_{i-1}}\},
\]
where
\(
c_t\in
(k^\dagger)^p(
\ol{u_1},\ldots,\ol{u_{n-i+2}}
)
\)
and $y_{t_j}\in k^\dagger$.

Each of the symbol $\{y_{t_1},\ldots,y_{t_{i-1}}\}$ corresponds to a $(i-1)$-fold wedge product of logarithmic differentials. Using the pigeonhole principle, they vanish over $k^\dagger(\ol{u_1}^{1/p},\ldots,\ol{u_{n-i+2}}^{1/p})$.  Applying
Lemma \ref{thm: kernel-of-modular-extensions}
again, we may therefore write
\[
s_\pi(\alpha)_{k^\dagger}
=
\sum_t
\{c_t,d_t,z_{t_1},\ldots,z_{t_{i-2}}\},
\]
where
\(
c_t,d_t\in
(k^\dagger)^p(
\ol{u_1},\ldots,\ol{u_{n-i+2}}
)
\)
and $z_{t_j}\in k^\dagger$. Suppose 
\[
c_t=\sum_{\mathbf{j}}
\lambda_{t,\mathbf{j}}^p
\prod_{r=1}^{n-i+2}\ol{u_r}^{j_r},
\qquad
d_t=\sum_{\mathbf{j}}
\mu_{t,\mathbf{j}}^p
\prod_{r=1}^{n-i+2}\ol{u_r}^{j_r},
\]
where $\lambda_{t,\mathbf{j}},\mu_{t,\mathbf{j}}\in k^\dagger$.
As only finitely many elements and relations are
involved in this expression, there exists a
finite intermediate extension
\[
k\subseteq k_0\subseteq k^\dagger
\]
over which the above identity is defined.
Since $k^\dagger$ is the fixed field of a
pro-$p$ Sylow subgroup, $[k_0:k]$ is prime
to $p$.

Let $K_0/K$ be the unramified lift of $k_0$, and put
\[
L_0=K_0(\pi^{1/p},u_1^{1/p},
\ldots,u_{n-i+2}^{1/p}).
\]
Then
\(
[L_0:L]=[k_0:k]
\)
is prime to $p$.

Choose lifts of the elements appearing in the
above expression. Let 
\[
\widetilde{c_t}= \sum_{\mathbf{j}}
\widetilde{\lambda_{t,\mathbf{j}}}^p
\prod_{r=1}^{n-i+2}u_r^{j_r},
\qquad
\widetilde{d_t}=
\sum_{\mathbf{j}}
\widetilde{\mu_{t,\mathbf{j}}}^p
\prod_{r=1}^{n-i+2}u_r^{j_r},
\] where the tilde above denotes a lifting in $\mc{O}_{K_0}^\times$ and define
\[
\alpha'=
\sum_t
\left\{
\widetilde{c_t},
\;
\widetilde{d_t},
\;
\widetilde{z_{t_1}},
\ldots,
\widetilde{z_{t_{i-2}}}
\right\},
\]
where
\[
\mathbf{j}
=
(j_1,\ldots,j_{n-i+2})
\in
\{0,\ldots,p-1\}^{n-i+2}.
\]

By construction, $\alpha'$ has the same
specialization as $\alpha_{K_0}$. Consequently,
\[
\alpha'
=
\alpha_{K_0}+\beta_0,
\qquad
\beta_0\in
\operatorname V^1(\K_i(K_0)/p).
\]

After restriction to $L_0$, we have
\[
\alpha'_{L_0}
=
\sum_t
\left\{
\sum_{\mathbf{j}}
\left(
\widetilde{\lambda_{t,\mathbf{j}}}
\prod_{r=1}^{n-i+2}u_r^{j_r/p}
\right)^p,
\;
\sum_{\mathbf{j}}
\left(
\widetilde{\mu_{t,\mathbf{j}}}
\prod_{r=1}^{n-i+2}u_r^{j_r/p}
\right)^p,
\;
\widetilde{z_{t_1}},
\ldots,
\widetilde{z_{t_{i-2}}}
\right\}.
\]

By Lemma \ref{thm:sum-of-pth-powers}
and Lemma \ref{thm: Kato-filtration-lemma},
we obtain
\[
\alpha'_{L_0}
\in
\operatorname V^{e_{L_0},e_{L_0}}
(\K_i(L_0)/p)
\subseteq
\operatorname V^{2e_{L_0}}
(\K_i(L_0)/p).
\]

Since $p$ is odd,
\[
2e_{L_0}>
\frac{pe_{L_0}}{p-1}.
\]
Thus, from \eqref{eq:higher-filtration}, we conclude that
\(
\alpha'_{L_0}=0.
\)
On the other hand, by
Lemma \ref{lem:V1-piece}, we have
\[
(\beta_0)_{L_0}=0.
\]
Therefore,
\(
\alpha_{L_0}=0.
\)

Finally, using the projection formula,
\[
N_{L_0/L}(\alpha_{L_0})
=
[L_0:L]\alpha_L=0.
\]
Since $[L_0:L]$ is prime to $p$, we obtain
\[
\alpha_L=0.
\]

\medskip

\noindent\textbf{Case 2: $p=2$.}

In this case, the condition $k=k^{p-1}$
is automatic. Since the image of
$s_\pi(\alpha)$ vanishes over
\[
k'
=
k(
\ol{u_1}^{1/2},
\ldots,
\ol{u_{n-i+2}}^{1/2}
),
\]
we have
\(
s_\pi(\alpha)\in\nu_i(k'/k).
\)

By Lemma \ref{thm: kernel-of-modular-extensions},
we may write
\[
s_\pi(\alpha)
=
\sum_t
\{c_t,y_{t_1},\ldots,y_{t_{i-1}}\},
\]
where
\[
c_t\in
k^2(
\ol{u_1},\ldots,\ol{u_{n-i+2}}
)
\]
and $y_{t_j}\in k$.

As in the previous case, the $(i-1)$ fold logarithmic
differentials vanish over $k'$. Applying
Lemma \ref{thm: kernel-of-modular-extensions}
again, we obtain
\[
s_\pi(\alpha)=
\sum_t
\{c_t,d_t,z_{t_1},\ldots,z_{t_{i-2}}\},
\]
where
\(
c_t,d_t\in
k^2(
\ol{u_1},\ldots,\ol{u_{n-i+2}}
)
\)
and $z_{t_j}\in k$.
Suppose 
\[
c_t= \sum_{\mathbf{j}}
\lambda_{t,\mathbf{j}}^2
\prod_{r=1}^{n-i+2}\ol{u_r}^{j_r},
\qquad
d_t =\sum_{\mathbf{j}}
\mu_{t,\mathbf{j}}^2
\prod_{r=1}^{n-i+2}\ol{u_r}^{j_r}.
\] 
Choose lifts \[
\widetilde{c_t}=
\sum_{\mathbf{j}}
\widetilde{\lambda_{t,\mathbf{j}}}^2
\prod_{r=1}^{n-i+2}u_r^{j_r},
\qquad
\widetilde{d_t}=
\sum_{\mathbf{j}}
\widetilde{\mu_{t,\mathbf{j}}}^2
\prod_{r=1}^{n-i+2}u_r^{j_r},
\] where the tilde above denotes a lifting in $\mc{O}_K^\times$ and put
\[
\alpha'= \sum_t\left\{\widetilde{c_t},
\;
\widetilde{d_t},
\;
\widetilde{z_{t_1}},
\ldots,
\widetilde{z_{t_{i-2}}}
\right\},
\]
where
\[
\mathbf{j}
=
(j_1,\ldots,j_{n-i+2})
\in
\{0,1\}^{n-i+2}.
\]

By construction,
\[
\alpha'=\alpha+\beta_0,
\qquad
\beta_0\in
\operatorname V^1(\K_i(K)/2).
\]

Restricting to $L$, we get
\[
\alpha'_L
=
\sum_t
\left\{
\sum_{\mathbf{j}}
\left(
\widetilde{\lambda_{t,\mathbf{j}}}
\prod_{r=1}^{n-i+2}u_r^{j_r/2}
\right)^2,
\;
\sum_{\mathbf{j}}
\left(
\widetilde{\mu_{t,\mathbf{j}}}
\prod_{r=1}^{n-i+2}u_r^{j_r/2}
\right)^2,
\;
\widetilde{z_{t_1}},
\ldots,
\widetilde{z_{t_{i-2}}}
\right\}.
\]

Thus $\alpha'_L$ is a sum of symbols whose
first two entries are sums of squares.

By the isomorphism
\eqref{eq:kato-top-graded-piece}, each such
symbol corresponds to a class in
$\operatorname{Br}(k')[2]$
(see \cite[Lemma 6.7]{Sri25v3}).

Since $k'/k$ is purely inseparable, by
\cite[Theorem 4.1.5]{Jacobson}, the hypothesis
\(
\operatorname{Br}(k)[2]=0
\)
implies that
\(
\operatorname{Br}(k')[2]=0.
\)
Consequently,
\(
\alpha'_L=0.
\)

Finally, by Lemma \ref{lem:V1-piece},
\(
(\beta_0)_L=0.
\)
Since $\alpha'=\alpha+\beta_0$, we conclude that
\[
\alpha_L=0.
\]

This completes the proof.
\end{proof}

\begin{Rem}\label{rem: equi-characteristic-case}
The equi-characteristic analogue of Theorem \ref{thm:Main-Theorem} is also true but with adjoining even lesser number of $p$-th roots. Let $K$ be a complete discretely valued field of characteristic $p>0$ with residue field $k$. Then from Cohen's structure theorem we have $K\simeq k((\pi))$. If $\{u_1,\ldots,u_n\}$ is a p-basis for $k$, we have 
\[
\Omega^1_K= \text{Span}_K \{du_1,\ldots,du_n,d\pi\}.
\] For $2\leq i\leq n+1$, let $L=K(\pi^{1/p},u_1^{1/p},\ldots,u_{n-i+1}^{1/p})$. Since we are adjoining $p$-th roots of $n-i+1$ many elements from the $p$-basis, using the pigeonhole principle, the restriction map 
\[
\Omega^i_K\to \Omega^i_L
\] is identically zero. Consequently from Theorem \ref{thm:B-G-K-theorem} it follows that 
\[
\operatorname{Res}:
\K_i(K)/p
\longrightarrow
\K_i(L)/p
\] is also identically zero. The case $i=n+2$ is trivial as the group $\K_i(K)/p\simeq \Omega^i_{\log,K}$ itself is zero. 
\end{Rem}
\section{Optimality of the period-index bounds} \label{sec: example}
 Consider a perfect field, say $\mathbb{F}_p$. Then define $k=\mathbb{F}_p(a)^{\text{perf}}$. Let $C$ be the Cohen ring with residue field $k$ and $K'=Frac(C)$. Set $K=K'(\zeta_p)$ and 
\[
 \alpha = \{1+(\zeta_p-1)^p\widetilde{a},\pi\}\in H^2(K,\mu_p),
\] where $\widetilde{a}$ is a lifting of $a$ in $\mc{O}_K^\times$. It splits over $K(\pi^{1/p})$ and it maps to $[a] $, which is a non-zero class in $H^1(k,\mathbb{Z}/p)$, under the Kato's isomorphism \eqref{eq:kato-top-graded-piece}. So $\ind(\alpha)=p$. This gives the optimality of the bound in Theorem \ref{thm:optimal-bounds} for $i=2$ and $n=0$. For the case $i=2$ and any $n\geq 1$ see \cite[Proposition 4.2, Remark 4.3]{CM18}. They used independent Artin-Schreier characters to produce a division algebra which is a tensor product of exactly $n$ many cyclic p-algebras.\par 
We also adapt a similar method. We attach appropriate number of independent variables over $\mathbb{F}_p$ and then take the perfect closure of that field. Then we take an iterated Laurent series field with $n$ many parameters. We choose the Cohen ring of this field and take its fraction field. This is a mixed characteristic complete discretely valued field of $p$-rank $n$.  We use Kato's map (see Theorem \ref{thm: Kato}) to reduce the computations to the equi-characteristic case (see Lemma \ref{lem:equal-characteristic}). \par 
If $\operatorname{char}F=0$ or $(\operatorname{char}F,m)=1$ then  $H^q_m(F):=H^q(F,\mu_m^{\otimes (q-1)})$. If $\operatorname{char}F=p>0$ and $m=p^r$ then 
\[
H^q_m(F):=H^q(F,(\mathbb{Z}/p^r)(q-1))\simeq H^1(F,W_r\Omega^{q-1}_{\log,k^s}).
\] This group can be also defined as the cokernel of the operator $C^{-1}-1$, where $C^{-1}$ is the inverse Cartier operator.\par
If $K$ is a complete (or more generally Henselian) discretely valued field with residue field $k$ then there is a canonical map 
\[
i^K_k: H^q(k)\to H^q(K).
\] If $\operatorname{char}K=\operatorname{char}k$, then it is defined naturally via $\operatorname{Gal}(K^s/K)\twoheadrightarrow \operatorname{Gal}(K_{nr}/K) \simeq \operatorname{Gal}(k^s/k)$. If $K$ is mixed characteristic $(0,p)$ then the prime-to-$p$ part is defined naturally as before and the $p$-primary part is defined as follows. For a class $[wdb_1/b_1\wedge \ldots\wedge db_{q-1}/b_{q-1}]\in H^q(k,(\mathbb{Z}/p^r)(q-1))$ we define $i^K_k([w\otimes b_1\otimes \ldots b_{q-1}])$ as the class of 
\[
i(w)\cup (\widetilde{b_1})\cup \ldots\cup (\widetilde{b_{q-1}}) \in H^q(K,(\mathbb{Z}/p^r)(q-1))
\] where $\widetilde{b_i}$ is a lifting of $b_i$ in $K$, the notation $(\cdot)$ denote the Kummer class of the corresponding element in $H^1(K,\mu_{p^r})$ and $i:W_r(k)\to H^1(k,\mathbb{Z}/p^r)\to H^1(K,\mathbb{Z}/p^r)$ is the composite of the map given by Artin-Schreier-Witt theory followed by the natural map induced from $\operatorname{Gal}(K^s/K)\to \operatorname{Gal}(k^s/k)$. \par 
In the following we need to consider the case of both mixed characteristic and equi-characteristic complete discretely valued fields.
\begin{Th}[\cite{KatoGaloisCohomology1982}, Theorem 3]\label{thm: Kato}
Let $K$ be a Henselian discretely valued field with residue field $k$ and $\pi$ be a uniformizer. Suppose $\operatorname{char}k=p$. Consider a homomorphism
\[
    I_{K,\pi}: H^q(k)\oplus H^{q-1}(k)\to H^q(K)
\] given by 
\[
    (a,b)\mapsto i^K_k(a)+i^K_k(b)\cup \pi
\] where $i^K_k(b)\cup \pi$ is obtained from the pairing
    \[
       H^{q-1}(K) \times K^\times \to H^q(K)
    \] which is defined by Kummer theory followed by taking the cup product in the case $\operatorname{char}K=0$, and in the case $\operatorname{char}K>0$, it is defined by 
    \[
        ([x\dlog(y_1)\wedge\ldots\dlog(y_{q-2})],y_{q-1})\mapsto [x\dlog(y_1)\wedge\ldots\dlog(y_{q-2})\wedge\dlog(y_{q-1})].
    \]Then $I_{K,\pi}$ is bijective on the prime-to-p component. In the p-primary component $I_{K,\pi}$ is injective and it surjects onto the p-primary component of the tamely ramified part $H^q_{tame}(K):=\operatorname{Ker}(H^q(K)\to H^q(K_{nr}))$.  
\end{Th}
Let $L/K$ be finite, with residue extension
\(\ell/k\), ramification index \(e\), and uniformizer
\(\varpi\). Write
\[
  \pi=u\varpi^e,
  \qquad u\in\mathcal O_L^\times.
\]
Then
\begin{equation}\label{eq:restriction}
  \res_{L/K} I_{K,\pi}(A,B)=I_{L,\varpi}
  \left(
    A_\ell+B_\ell\wedge \dlog(\bar u),\,
    eB_\ell
  \right).
\end{equation}
Consequently, if \(I_{K,\pi}(A,B)\) vanishes over $L$,
Theorem \ref{thm: Kato} gives
\begin{equation}\label{eq:two-equations}
  A_\ell+B_\ell\wedge \dlog(\bar u)=0,
  \qquad
  eB_\ell=0.
\end{equation} \par
For an odd prime \(p\), any $n\geq 0$ and $2\leq i\leq n+2$ we give examples of a class $\alpha\in H^i(K,\mu_p^{\otimes(i-1)})$ for a complete discretely valued field \(K\) of characteristic zero having residue field $k$ of characteristic $p$ and $p$-rank \(n\) such that $\operatorname{ind}(\alpha)=p^{n-i+3}$. Together with Corollary \ref{thm: better-stable-splitting-bounds} this shows that the bounds for the splitting dimensions and generalized splitting dimensions that we obtain are optimal.\par
\begin{Lem}
\label{lem:auxiliary-as}
Let $F$ be a perfect field of characteristic $p$, and suppose that for each $I\subseteq\{1,\ldots , m\}, |I|=q-1$ and $J\subseteq\{1,\ldots, m\}, |J|=q-2$ there are $\mathbb{F}_p$ linearly independent classes
\[
[a_I] \textrm{ and }[b_J]\in F/\wp(F).
\]
Put
\[
k=F((t_1))\cdots((t_m)).
\]
Choose $z_J$ satisfying $z_J^p-z_J=b_J$, and set
\[
F'=F(z_J: J\subset \{1,\ldots,m\},  |J|=q-2),
\qquad
k'=F'((t_1))\cdots((t_m)).
\]
Moreover, let $q\geq2$, and suppose 
\[
A=
\sum_{\substack{
I\subseteq\{1,\ldots,m\}\\
|I|=q-1
}}
[a_I\,\dlog t_I]
\in H_p^q(k),
\qquad
B=\sum_{\substack{
J\subseteq\{1,\ldots,m\}\\
|J|=q-2
}}
[b_J\,\dlog t_J]
\in H_p^{q-1}(k),
\] where for $I=\{i_1<\ldots<i_r\}$
\[
\dlog(t_I):=\dlog(t_{i_1})\wedge \ldots \wedge \dlog(t_{i_r}),
\] and if $I=\varnothing$ then $\dlog(t_I)=1$.
\par 
If $\ell/k$ is finite and $u\in \ell^\times$ satisfies
\(
A_\ell+B_\ell \wedge \dlog u=0,
\)
then
\(
\operatorname{ind}(A_{k'})\mid[\ell:k].
\)
\end{Lem}

\begin{proof} Clearly the coefficients of $B$ vanish over $k'$. If $\ell':=\ell k'$, then restricting the equation over $\ell'$
\[
A_\ell +B_\ell\wedge \dlog u =0 
\] gives $A_{\ell'}=0$. Hence we have 
\[
\ind(A_{k'})\mid [\ell':k']. 
\] Notice that since the Artin–Schreier characters are linearly independent the extensions $F(z_J)$ are linearly disjoint and hence $k'/k$ is a Galois extension. \par 
\[
\begin{tikzpicture}[every node/.style={inner sep=3pt}]
  \node (top)   at (0, 2.4)    {$\ell'$};
  \node (left)  at (-1.5, 1.2) {$\ell$};
  \node (right) at (1.5, 1.2)  {$k'$};
  \node (meet)  at (0, 0)      {$\ell\cap k'$};
  \node (base)  at (0, -1.1)   {$k$};

  \draw (top) -- (left);
  \draw (top) -- (right);
  \draw (left) -- (meet);
  \draw (right) -- (meet);
  \draw (meet) -- (base);
\end{tikzpicture}
\]
By \cite[Theorem 5.5]{Morandi}, we have 
\( [\ell':k']= [\ell:\ell \cap k'] \) and \([\ell:\ell\cap k'] \mid [\ell:k]\). Therefore the lemma follows. 
\end{proof}
Let $F$ be any perfect field of characteristic \(p\).
Suppose that for each \(I\subseteq\{1,\ldots,n\}\) with \(|I|= q-1\),
there are \(a_I\in F\) such that
\(
  [a_I]\in F/\wp(F)
\)
are \(\Fp\)-linearly independent. For example, $F$ is the perfect closure of $\mathbb{F}_p(a_I:I\subseteq \{1,\ldots,n\},|I|=q-1)$, where $a_I$'s are algebraically independent over $\mathbb{F}_p$. Let
\[
  k_n=F((t_1))\cdots((t_n)),
\]
\begin{Lem}
\label{lem:equal-characteristic}
Let \(2\leq q\leq n+1\). With the notations as above,
define
\[
  \Theta_{n,q} =\sum_{\substack{I=\{j_1<\cdots<j_{q-1}\}\subseteq\{1,\ldots,n\}
       }} [a_I\dlog t_I]\in H^q_p(k_n).
\]
Then every finite extension $E/k_n$ satisfying
$(\Theta_{n,q})_E=0$ has
\[
  p^{n-q+2}\mid[E:k_n].
\] In fact, $\ind(\Theta_{n,q})=p^{n-q+2}$.  
\end{Lem}

\begin{proof}
We use induction on \(n\).\par 
For every \(n\geq 1\), the case $q=2$ follows from \cite[Proposition 4.2]{CM18}. This also covers the base case of the induction since for \(n=1\) we have \(q=2\). Thus we may assume $q\geq 3$. \par 
We assume whenever we have a perfect field $F$ of characteristic $p>0$ having linearly independent Artin-Schreier characters $[b_I]$ and an iterated Laurent series field over $F$ in $n-1$ parameters 
\[
F'=F((s_1))\ldots((s_{n-1})),
\]
then for any $2\leq q'\leq n$, the class
\[
\sum_{I=\{j_1<\ldots<j_{q'-1}\}\subseteq \{1,\ldots,n-1\}} [b_I\dlog s_I]\in H^{q'}_p(F')
\] has index exactly $p^{n-q'+1}$.
\medskip
\noindent

Assume \(n\geq2\) and write
\(
  k_n=k_{n-1}((t_n)).
\)
Using Theorem \ref{thm: Kato}
\[
  \Theta_{n,q}=I_{k_n,t_n}(A,B),
\]
where
\[
  A=
  \sum_{ I=\{j_1<\cdots<j_{q-1}\}\subseteq\{1,\ldots,n-1\}
       }
  [a_I\dlog t_I] \in H^q_p(k_{n-1}),
\]
and
\[
  B=
  \sum_{\substack{
       J=\{j_1<\cdots<j_{q-2}\}\subseteq\{1,\ldots,n-1\}
       }}
  [a_{J\cup\{n\}}\dlog t_J]\in H^{q-1}_p(k_{n-1}).
\]

An empty sum is understood to be zero.

Let \(L/k_n\) be a finite extension that splits $\Theta_{n,q}$.
Extend the \(t_n\)-adic valuation to \(L\).
Let \(\ell/k_{n-1}\) be the residue extension and \(e\)
be the ramification index. Then
\[
  [L:k_n]=e[\ell:k_{n-1}].
\]
Writing \(t_n=u\varpi^e\) for some unit $u$, equation
\eqref{eq:two-equations} gives
\begin{equation}\label{eq:induction-equations}
  A_\ell+B_\ell\wedge(\dlog\Bar{u})=0,\qquad
  eB_\ell=0.
\end{equation}

\medskip
\noindent
\emph{Case 1: \(p\nmid e\).}
Since \(pB_\ell=0\), the second equation implies \(B_\ell=0\).
The class \(B\) involves at most \(n-1\) parameters and lives in cohomological degree \(q-1\), which is in the range between $2$ and $n$. So the induction hypothesis can be applied and we obtain
\[
  p^{n-q+2}\mid[\ell:k_{n-1}],
\]
and hence \(p^{n-q+2}\mid[L:k_n]\).

\medskip
\noindent
\emph{Case 2: \(p\mid e\).} If $n-q+2=1$ then $p\mid e[\ell:k_{n-1}]=[L:k_n]$. So the lemma is immediate. \par 
With notations as in Lemma~\ref{lem:auxiliary-as}, there is an extension $F'/F$ such that, for
$k'=F'((t_1))\cdots((t_{n-1}))$,
\[
\operatorname{ind}(A_{k'})\mid[\ell:k_{n-1}].
\]
The induction hypothesis gives
$p^{n-q+1}\mid\operatorname{ind}(A_{k'})$.
Since $p\mid e$, it follows that
\[
p^{n-q+2}\mid e[\ell:k_{n-1}]=[L:k_n].
\]\par 
Since, $k_n(t_1^{1/p},\ldots, t_{n-q+2}^{1/p})$ splits $\Theta_{n,q}$ we get that $\ind(\Theta_{n,q})\mid p^{n-q+2}$.
\end{proof}
\begin{Rem}
    Lemma \ref{lem:equal-characteristic} also shows the optimality of the equi-characteristic vanishing result mentioned in Remark \ref{rem: equi-characteristic-case}.
\end{Rem}\par

Now we give example of a complete discretely valued field $K$ of mixed characteristic $(0,p)$, with residue field $k$ of $p$-rank $n$ and a class $\alpha\in H^i(K,\mu_p^{\otimes (i-1)})$ such that $\ind(\alpha)=p^{n-i+3}$. This will show the optimality of the bounds in Corollary \ref{thm: better-stable-splitting-bounds}.

\par \subsection*{Example:} Lemma \ref{lem:equal-characteristic} tells that in the equi-characteristic case the Artin-Schreier characters decide the index of the class. We use Kato's injection \ref{thm: Kato} to build a class in $H^i(K,\mu_p^{\otimes (i-1)})$ by choosing a pair of classes from $H^i_p(k)\oplus H^{i-1}_p(k)$. In fact, we choose $K$ such that $\zeta_p\in K$ thereby $H^i_p(K)\simeq \K_i(K)/p$.\par 
Fix an odd prime $p$. Let
\[
  \mathcal I=\left\{I\subseteq\{1,\ldots,n+1\}: |I|=i-1
  \right\}.
\]
Choose algebraically independent variables
\(a_I\), indexed by \(I\in\mathcal I\), and put
\[
  F=\Fp(a_I:I\in\mathcal I)^{\perf}.
\]
The classes \([a_I]\) are independent in \(F/\wp(F)\).\par

Let
\(
  k=F((t_1))\cdots((t_n)).
\)
Let $C$ be a Cohen ring of $k$, and set $K'=\Frac(C).$ Define 
\[
    K=K'(\zeta_p)
\] where $\zeta_p$ is a primitive p-th root of unity. 

Here $K/K'$ is a totally ramified extension of degree $p-1$ with uniformizer $\pi:= \zeta_p-1$. Since $K$ contains a primitive p-th root of unity we may identify 
\[
    H^i(K,\mu_p^{\otimes(i-1)}) \simeq H^i(K,\mu_p^{\otimes i})\simeq \K_i(K)/p.
\]
\par

Choose lifts $T_j\in \mc{O}_K^\times$ of $t_j$, and set
\[
  X_j=T_j\quad(1\leq j\leq n),
  \qquad
  X_{n+1}=\pi.
\]
For each \(I\in\mathcal I\), let
$\widetilde{a_I}\in \mc{O}_K^\times$ be a lift of $a_I$.

Define
\begin{equation}\label{eq:alpha}
  \alpha:= \sum_{\substack{
       I=\{j_1<\cdots<j_{i-1}\}\in\mathcal I
       }}
  \{1+\pi^p\widetilde{a_I},X_{j_1},\cdots,X_{j_{i-1}}\}
  \in \K_i(K)/p.
\end{equation}
The symbol $\alpha$ corresponds to the class 
\[
\sum_{I=\{j_1<\ldots<j_{i-1}\}\in \mc{I}} \inf([a_I]) \cup (X_{j_1})\cup \ldots \cup (X_{j_{i-1}})\in H^i(K,\mu_p^{\otimes (i-1)}),
\] where $\operatorname{inf}:H^1(k,\mathbb{Z}/p)\to H^1(K,\mathbb{Z}/p)$ is the inflation map induced by $\Gal(K^s/K)\to \Gal(k^s/k)$.
\begin{Th}\label{thm:example}
With the above notations, the index of the class $\alpha$ is precisely $p^{n-i+3}$. Thus the bounds obtained in Corollary \ref{thm: better-stable-splitting-bounds} are optimal.  
\end{Th}

\begin{proof} We may assume $i\geq 3$, since for $i=2$ it is already known that the bounds for $\operatorname{Br}_p\operatorname{dim}(K)$ are optimal \cite[\S 5]{BH}. \par Set $d:=n-i+3$.
By the Kato isomorphism \eqref{eq:kato-top-graded-piece}
\[
  \alpha=I_{K,\pi}(A,B),
\]
where
\[
  A=
  \sum_{\substack{
       I=\{j_1<\cdots<j_{i-1}\}\subseteq\{1,\ldots,n\}
       }}
  [a_I\dlog t_I]
  \in H^i_p(k)
\]
and
\[
  B=
  \sum_{\substack{
       J=\{j_1<\cdots<j_{i-2}\}\subseteq\{1,\ldots,n\}
       }}
  [a_{J\cup\{n+1\}}\dlog t_J]
  \in H^{i-1}_p(k).
\]
\medskip
\noindent

We first prove that for every finite extension $L/K$ that splits $\alpha$, $p^d\mid [L:K]$.

Let $L/K$ be any finite extension with $\alpha_L=0$.
Let $\ell/k$ be the residue extension and $e$ the
ramification index. We have
\[
  [L:K]=e[\ell:k].
\]
Choose a uniformizer \(\pi_L\) in \(L\). Then
\[
  \pi=u\pi_L^e, \qquad u\in\mc{O}_L^\times. 
\]
By \eqref{eq:restriction} and Kato's injection,
\begin{equation}\label{eq:mixed-equations}
  A_\ell+B_\ell\wedge \dlog(\bar u)=0,
  \qquad
  eB_\ell=0.
\end{equation}

\emph{Case 1: \(p\nmid e\).} The
second equation in \eqref{eq:mixed-equations} implies $B_\ell=0$. \par
Apply Lemma \ref{lem:equal-characteristic} to $B$, with $q=i-1$. We get $p^d\mid[\ell:k]$ and hence $p^d\mid[L:K]$. \par 

\emph{Case 2: \(p\mid e\).} If \(d=1\), then $p\mid e[\ell:k]=[L:K]$. So the theorem follows. So let $d\geq 2$.

By Lemma~\ref{lem:auxiliary-as}, there is an extension $F'/F$ such that, for
$k'=F'((t_1))\cdots((t_n))$,
\[
\operatorname{ind}(A_{k'})\mid[\ell:k].
\]
Lemma \ref{lem:equal-characteristic} gives
\[
p^{n-i+2}=p^{d-1}\mid\operatorname{ind}(A_{k'}).
\]
Combining this with $p\mid e$, we obtain
\[
p^d\mid e[\ell:k]=[L:K].
\]
\medskip
\noindent
The extension 
\(
  L_0=
  K\left(
    \sqrt[p]{\pi},
    \sqrt[p]{T_1},\ldots,\sqrt[p]{T_{d-1}}
  \right),
\) is of degree at most $p^d$ and it splits $\alpha$. Thus we obtain
\[
  \ind(\alpha)=p^d=p^{\,n-i+3}.
\]
\end{proof}

\begin{Rem}
    The above example is also true for $p=2$ and $i=n+1,n+2$.
\end{Rem}
\begin{Rem}
    The above example can be generalized to construct classes in $H^i(K,\mu_p^{\otimes (i-1)})$ for $i\geq 2$, of index $p^r$ for each $1\leq r\leq n-i+3$. From the example it is clear that the index is controlled by the number of parameters in the iterated Laurent series field. Let
    \[
    k_m=F((t_1))\ldots ((t_m))
    \] where $m=r+i-3$ and 
    we choose the pair $(A_m,B_m)\in H^i_p(k_m)\oplus H^{i-1}_p(k_m)$ as in Theorem \ref{thm:example} from the subfield $k_m$ of $k$ for each $2\leq r \leq n-i+3$. If $r=1$, i.e., $m=i-2$, choose $A_m=0$ and $B_m=a_{J\cup \{m+1\}}\dlog t_J$, where $J=\{1,2,\ldots ,m\}$.
    
    Define $A=(A_m)_k$ and $B=(B_m)_k$. The index is preserved under restriction from $k_m$ to $k$. For $i=2$ case see \cite[Lemma 5.4]{HHK09}. For $i\geq 3$, this can be shown using the injectivity of Theorem \ref{thm: Kato}. Suppose $\gamma\in H^i_p(k_m)$. It is clear that $\ind(\gamma_{k_{m+1}})\mid \ind(\gamma)$. \par 
    We have 
    \[
    I_{k_{m+1},t_{m+1}}(\gamma,0)=\gamma_{k_{m+1}}.
    \] So if $\ell/k_{m+1}$ splits $\gamma_{k_{m+1}}$ with uniformizer $\varpi$ and the residue extension $\ell'/k_m$, then 
    \[
    I_{\ell,\varpi}(\gamma_{\ell'},0)=(\gamma_{k_{m+1}})_{\ell}=0.
    \] From the injectivity of Kato's map, $\gamma_{\ell'}=0$ and we get $\ind(\gamma)\mid [\ell':k_m]\mid [\ell:k_{m+1}]$. This shows $\ind(\gamma)\mid \ind(\gamma_{k_{m+1}})$. Repeating this we obtain $\ind(\gamma)=\ind(\gamma_{k})$. The class 
    \[
    \alpha_r:=I_{K,\pi}(A,B)
    \] will have index $p^{m-i+3}=p^r$. \par 
\end{Rem}

\printbibliography
\end{document}